\documentclass[12pt]{amsart}
\usepackage[top=1.2in, left=1.2in, right=1.2in, bottom=1.2in]{geometry}
\usepackage[utf8]{inputenc}
\usepackage{amsmath,amsfonts,amssymb,epsfig}
\usepackage{delarray}
\usepackage{graphicx}
\theoremstyle{definition}

\theoremstyle{remark}

\numberwithin{equation}{section}

\newcommand{\bbR}{\mathbb R}

\newcommand{\bbC}{\mathbb C}

\newcommand{\bbK}{\mathbb K}

\begin{document}

\title[Singularities of integrable dynamical systems]{Singularities of integrable dynamical systems:
\\ A survey from a personal perspective}

\author{Nguyen Tien Zung}
\address{University of Toulouse and Torus AI}
\email{tienzung@math.univ-toulouse.fr, ntzung@torus.ai}

\date{This version: November 2026}


\begin{abstract}
This survey paper covers many topics about the singularities
of integrable Hamiltonian and non-Hamiltonian systems. It is written from my very personal perspective, with a bias in favor of what I know best. 

\bigskip

\emph{Dedicated to the memory of Professor Lê D\~ung Tr\'ang,
Professor Michèle Audin and Professor Lê H{\^o}ng Vân} 
\end{abstract}
\maketitle

{
\parskip -1pt
\begin{small}
\tableofcontents
\end{small}
}

\section{Introduction}

The world is \emph{dynamic}, it changes all the time. Not only Ptolemy with his famous book Almagest (Mathematike Syntaxis) \cite{Ptolemy_Almagest} on geometry and planetary motions, but everyone wanted to predict the movements, the events. Some events are harder to predict than others. For example, nobody can predict the temperature of their city at a given time just one month in advance. 
A movement, or a whole space of hypothetical movements, which can be calculated and predicted, is called an \emph{integrable} system. Most systems presented in mechanics and physics textbooks are integrable, together with methods to deal with them. 

At the end of the 19th century, Bruns \cite{Bruns_FirstIntegral1887}, Poincaré \cite{Poincare_Mecanique1892}, Kowalevski \cite{Kowalevski_Rigid1889} and other mathematicians started to realize that there are plenty of \emph{non}-integrable dynamical systems, and that there are strong obstructions to integrability. During the 20th century, it became fashionable to talk about 
\emph{chaotic} systems, the opposite of integrable. Kolmogorov \cite{Kolmogorov_Entropy1958} and other people introduced various notions of entropy as a measure of chaos, Smale \cite{Smale_Horseshoe1967} showed a very simple ``horseshoe'' mechanism for smooth dynamical systems to contain completely random sub-systems called Bernoulli shifts, and the ``butterfly'' of Lorenz \cite{Lorenz_Butterfly1963} gave rise to the notorious butterfly effect metaphor of hyperbolicity and chaos. It is as though most dynamical systems in the universe are chaotic, while integrable systems are very few and far between.

Nevertheless, the world is still very integrable! Our own solar system is integrable (plus small perturbations); without its integrability and stability life on earth would not exist. The atoms also (quantum) integrable
systems\footnote{Physicists say that multi-electron atoms are non-integrable in the sense that close-form solutions do not exist, however they may still be integrable in geometrical sense.}. Why this apparent paradox of ``very rare'' integrable systems which can in fact be seen everywhere? The reason is that, while chaotic systems can disintegrate and disappear quickly, (proper) integrable systems are \emph{quasi-periodic} (Liouville's theorem \cite{Liouville_Integrable1855}) and very \emph{stable}, they can survive perturbations and persist for a very long time, even an eternity, 
according to the celebrated KAM (Kolmogorov-Arnold-Moser) theory \cite{Arnold_Stable1963,Kolmogorov_Stable1954,Moser_Stable1973}. The very strong stability of integrable systems more than compensates for their rarity. 

Besides physical applications, there are also pure mathematical reasons for studying integrable systems, because they are very beautiful objects connected to a lot of different things, including Lie groups and Lie algebras, representation theory, Galois theory, Riemannian geometry, symplectic geometry, algebraic geometry, combinatorics, toric manifolds and their generalizations, etc. Just to cite one beautiful result on Lie algebras, conjectured by Mishchenko and Fomenko \cite{MischenkoFomenko_Integrable1981}
and proved by Sadetov and Bolsinov \cite{Sadetov_MF2004,Bolsinov_MF2016}: \emph{Let $\mathfrak{g}$ be an arbitrary Lie algebra of finite dimension over a field of characteristic 0. Then on its dual $\mathfrak{g}^*$ there is a complete set of commuting polynomials.} 

I was first introduced to integrable systems by Anatoly T. Fomenko in 1989 when I became a 3rd year undergraduate student under his supervision. 
At that time, Fomenko was building a Morse theory for integrable Hamiltonian systems \cite{Fomenko_Morse1986,FomenkoZieschang_Integrable1990}, and he wanted to see if every 2-degree-of-freedom integrable system on a regular compact isoenergy 3-manifold could be perturbed in such a way that it remains integrable and all singularities become simple. He posed to me that question, and a few months later I solved it by first showing the existence of \emph{torus actions} around the singularities. This result became my first research article \cite{Zung_Bott1990}. Since then, I have spent more than 35 years studying integrable systems, their geometry and their singularities. So I felt qualified and also compelled to write a survey on the subject. 

This survey article will be special in several ways:

- First, I will try to write it in such a way that non-specialists and even non-mathematicians will be able to understand most of what I want to say. In particular, I will mainly talk about the ideas, concepts and their significance using words, and skip most formulas and formal statements. Mathematicians interested in precise formulas and statements can easily find them in the references.

- Second, this survey will be rather subjective, from my personal perspective, and I will add a lot of historical context to it. 

- Third, it will be the first time that I ask AI to assist me in the preparation of a mathematical article. I believe that AI will completely change the way we do mathematics.

- Last but not least, this article is dedicated to the memory of my three great friends and mentors, Professor Lê D\~ung Tr\'ang, 
Professor Michèle Audin and Professor Lê Hông Vân. Let me just call them Tr\'ang, Michèle and Vân, affectionately. 

Tr\'ang, Michèle and Vân were not only famous mathematicians
but also extremely kind and positive people, and I owe a lot of my mathematical career to them. It was Vân who introduced me to my supervisor A.T. Fomenko in Moscow, which eventually led to my study of integrable systems. She also introduced me to her sister, who became my wife. Vân and I were very close, not only by family ties but also by common mathematical interests, from symplectic geometry to machine learning to epidemics modeling. In 1991 I finished my Master's degree in Moscow exactly at the time of the collapse of the Soviet Union, and I would have quit mathematics completely if not for an invitation from Tr\'ang to attend a summer workshop on singularities that year in ICTP. Over the years, I would see Tr\'ang many times and even knew his food preferences. 
It was Michèle who took me to France to defend my PhD thesis
in Strasbourg while I was in Trieste. Then she helped me get a CNRS researcher position, and then a professor position. She even intervened to get me visas to go to some places when I didn't yet have a French passport. She also went with me to Vietnam to give courses there, etc. And when she became a writer, I also got literature books from her.

Tr\'ang, Michèle and Vân all passed away in the last year, and each time it was a great shock and a great loss for me. I wish I could write for each of them a separate paper with a beautiful new theorem. However, I am not sure I will be able to do that, so, to be on the safe side,  I write this survey paper, which is somewhat related to the main mathematical interests of Tr\'ang (singularity theory), Michèle (integrable systems) and Vân (symplectic geometry), and dedicate it to all three. I hope that they will forgive me for not being able to write a separate paper for each of them at this time, and I hope that they would, or will, enjoy reading this paper, wherever they are now (and they are probably everywhere now, and hence also with me). 

\section{Preliminaries}

Famous examples of integrable systems include symmetric spinning tops that children love to play
with 
(\emph{Lagrange tops}), rigid bodies spinning around their center of gravity (\emph{Euler tops}), the Kepler problem (solar system), harmonic oscillators (and also damped and stochastic oscillators), non-linear Schrödinger equations in optics, soliton waves, Heisenberg spin chains, quantum atom models, etc. There are many books on integrable systems from different points of view; 
\cite{Audin_Tops1996,Audin_Integrability2001,Audin_Torus2004,
BolsinovFomenko_Integrable2004,CushmanBates_IntegrableBook2015,
Fomenko_Integrability1988,
LermanUmanskii_Book1998, KappelerPoschel_KdVKAM2003, Morales_Galois1999,
Zhang_Book2017} are some books close to the main topics of this paper.

In this paper, by a dynamical system I will mean a continuous-time deterministic system represented by a vector field on a finite-dimensional manifold. People also study discrete-time systems (generating maps instead of vector fields), infinite-dimensional systems (evolutionary equations or PDEs), quantum systems (operators instead of vector fields), and stochastic systems (with noise and diffusion), and the notion of integrability can be extended to these different situations as well.

A function $f$ on a manifold $M$ is called a \emph{first integral}, or a \emph{conservation law}, of a vector field $X$ 
if $f$ is preserved by $X$, i.e. $X(f) = 0$. A vector field $Y$ is called an (infinitesimal) \emph{symmetry} of $X$ if $Y$ commutes with $X$, i.e. $[X,Y] = 0$. From the geometric point of view, a dynamical system is integrable if it admits enough first integrals and symmetries. More precisely, following Bogoyavlenskij
\cite{Bogoyavlenskij}: 

\textit{A vector field $X$ on a manifold $M$ of dimension $m$ is \emph{integrable} in the non-Hamiltonian sense if there is a natural number $p \leq m$,
$p$ pairwise commuting linearly independent
vector fields  $X_1 = X, X_2, \hdots, X_p$, and $q = m-p$ functionally independent 
common first integrals $F_1,\hdots, F_q$ for the
vector fields $X_1,\hdots, X_p,$ i.e., $X_i(F_j) =0\  \forall\ i,j$.}

Very often, the phase space $M$ is equipped with a natural \emph{symplectic structure}, i.e. a nondegenerate closed differential 2-form $\omega$ on $M$, and $X$ is a \emph{Hamiltonian system}. For example, in the Hamiltonian formulation of classical mechanics, we have a \emph{configuration space} $N$ of all possible configurations (positions together with orientations), and $M =T^*N$ is the cotangent bundle of $N$ together with its canonical symplectic form $\omega = \sum_{i=1}^n dp_i \wedge dx_i$, where $(x_i)_{i=1,\hdots,n}$ is a coordinate system on the configuration space $N$, and the $p_i$ denote the corresponding momenta. 

Given a symplectic phase space
$(M,\omega)$ and a function $H : M \to \mathbb{R}$, called the \emph{total energy} function, or the
\emph{Hamiltonian function}, the Hamiltonian system $X = X_H$ is completely determined by its total energy via the formula $dH = - X_H \lrcorner \omega$. We will say that
$X_H$ has $n$ \emph{degrees of freedom}, where  $ n = \frac{m}{2}$ is half the 
dimension of the symplectic manifold $(M,\omega)$.

The Hamiltonian formalism works well for closed (energy-conserving) systems without non-holonomic constraints. When there are non-holonomic constraints or energy dissipation, then the system is non-Hamiltonian, and for them we need to use the integrability definition in the non-Hamiltonian sense. 

For Hamiltonian systems, the famous theorem of Emmy Noether 
\cite{Noether_Conservation1918} relates symmetries with conservation laws (for example, the rotations give rise to  conserved angular momenta), so we need only $n$ commuting first integrals on a symplectic manifold of dimension $m=2n$ to automatically get $n$ commuting infinitesimal symmetries (the Hamiltonian vector fields of these first integrals), and the system will
be integrable because we have a total of $n+n = 2n = m$ commuting symmetries and first integrals. This is the classical notion of \emph{Hamiltonian integrability}, or integrability \emph{à la Liouville},
which is a special case of more general, non-Hamiltonian integrability. 

Besides Noether's theorem, there are other well known algebraic constructions for finding first integrals and showing integrability of a dynamical system, such as Magri's theorem
\cite{Magri_BiHamiltonian1978,Magri_BiHamiltonian1980}, according to which \emph{bi-Hamiltonian structures} give rise to commuting first integrals. 

There are several generalized notions of Hamiltonian integrability, including 
the ``generalized Liouville integrability'' due to Nekhoroshev \cite{Nekhoroshev_Integrable1972},
the ``non-commutative integrability'' due to Mishchenko and Fomenko \cite{MF_Noncommutative1978}, 
and integrability on presymplectic or Poisson or
Dirac or contact manifolds etc. instead of symplectic manifolds, see \cite{Zung_AA2018} and references therein.
All these generalized Hamiltonian integrability notions are particular cases of 
integrability in the non-Hamiltonian sense.

When studying an integrable system, we often study not just one integrable vector field $X$, but ``the whole team'' of
commuting vector fields and first integrals $(X_1, \hdots, X_p, F_1,\hdots, F_q)$, where $X_1 = X$ is the original vector field and $p+q=m$ is the dimension of the manifold. In the classical Hamiltonian case ``à la Liouville'' we will assume that $p=q$ and $X_i$ is the Hamiltonian vector field of $F_i$. 

The geometric description of an integrable system $(X_1, \hdots, X_p, F_1,\hdots,F_q)$ near a regular compact common level set $L = \{F_1 = const_1, \hdots, F_q = const_q\}$ of its first integrals is given by
Liouville's theorem \cite{Liouville_Integrable1855} and its straightforward generalizations:
\begin{itemize}
\item \emph{Liouville tori}: $L$ and the nearby common level sets of the first integrals are called Liouville tori; they are  isomorphic to $\mathbb{T}^p$ (Cartesian product of $p$ circles).
\item \emph{Angle variables}: There is a semi-local coordinate system $(x_1,\hdots,x_q,\theta_1,\hdots,\theta_p)$ around $L$,
where the coordinates $\theta_i$ are periodic, i.e. defined modulo $2\pi$, and are called angle variables.
The first integrals depend on $(x_1,\hdots,x_q)$ only.
\item \emph{Quasi-periodicity}: The vector field $X$ is constant on each Liouville torus, i.e. it can be written as
$X = \sum_{i=1}^p g_i(x_1,\hdots,x_q) {\partial}/{\partial \theta_i} ,$ and its flow is quasi-periodic.
\item \emph{Liouville torus action}: The vector fields  ${\partial}/{\partial \theta_1},\dots, {\partial}/{\partial \theta_p}$ generate a 
$\mathbb{T}^p$-action  around $L$ that preserves the system, called the associated Liouville torus action.
\end{itemize}

Moreover, if the system is integrable à la Liouville, with $p=q=n=m/2$, then the Liouville torus action is Hamiltonian, and the coordinates $(x_1,\hdots,x_n,\theta_1,\hdots,\theta_n)$ can be chosen so that the symplectic form will have the standard form $\omega = \sum_{i=1}^n dx_i \wedge d\theta_i$. In this case, $(x_1,\hdots,x_n,\theta_1,\hdots,\theta_n)$ are called \emph{action-angle variables}. 

The theorem about existence of action-angle variables was first proved by the astrophysicist H. Mineur 
\cite{Mineur-AA1935,Mineur-AA1935-37} in 1935, though it is often called Arnold-Liouville theorem (the correct name, in my opinion, would be Liouville--Mineur theorem). The motivation for Mineur to prove this theorem was the quantization method due to Sommerfeld (and also Bohr, Epstein, Wilson, etc.) in quantum mechanics \cite{Sommerfeld_Quantum1916}. Einstein in his 1917 paper  \cite{Einstein_Quantization1917} was the first to propose taking integrals of differential 1-forms on 1-cycles on Liouville tori to obtain action functions used in quantization.

Just as functions usually have singular points, integrable systems also have singularities, the places where something vanishes.
A point $x$ is called a \emph{singular point} of an integrable system $(X_1, \hdots, X_p, F_1,\hdots,F_q)$ if the vector fields $X_1,\hdots, X_p$ become linearly dependent at $x$, or the functions $F_1,\hdots, F_q$ become functionally dependent at $x$, i.e., $X_1\wedge \hdots \wedge X_p (x) = 0$ or $dF_1 \wedge \hdots \wedge dF_q (x) = 0$. Note that a point $x$ can be singular even when $X(x) \neq 0$: singularity here is with respect to not only $X$ but ``the whole team''. 

We also have the notions of \emph{singular orbits} and \emph{singular level sets}. Here, by an orbit we mean not an orbit of $X$, but rather an orbit of the whole set of commuting vector fields $X_1,\hdots, X_p$, and by a level set we mean a joint level set of the first integrals $F_1,\hdots,F_q$. An orbit or a level set is singular if it contains a singular point. When we talk about a singularity of an integrable system, we mean one of the three levels, depending on the context: a singular point, a singular orbit, or a singular level set. 

 Similarly to the Morse theory of functions on manifolds,  many global topological and geometrical properties of integrable systems and their ambient manifolds can be obtained from local and semi-local properties of their singularities. For example, by looking at singularities, Fomenko \cite{Fomenko_Morse1986} pointed out that a compact isoenergy 3-manifold of an integrable Hamiltonian system with 2 degrees of freedom must belong to a very special class of 3-manifolds called \emph{graph manifolds}  
studied by Waldhausen \cite{Waldhausen_Graph1967}. 

Other phenomena, such as monodromy (which leads to non-existence of global quantum numbers in quantum integrable systems), and Kolmogorov non-degeneracy condition in KAM theory, can also be seen by looking at the singularities. The quantization of a classical integrable Hamiltonian system near a singularity \cite{ColinSan_Quantization2003, CharlesSan_Semiclassical2008} also involves the topological structure and the normal form of that singularity. 

In this survey, we will look at the following natural questions about the singularities of integrable systems:

\begin{itemize}
\item To what extent can Liouville torus actions and action-angle variables survive near singularities?
\item How to describe the local (around a point) or semi-local (around a singular orbit or level set) 
behavior of a singularity of an integrable system?
\item In particular, how can we normalize an integrable system near a singularity?
\item Can we decide whether a dynamical system is integrable or not just by looking at a singularity
or a particular solution?
\item How to classify the singularities?
\item How can we relate global invariants of integrable systems to local or semi-local invariants of their singularities?
\item What can we say about the perturbations, or the quantization, of an integrable system, by looking at its singularities?
\item What about the infinite-dimensional case (integrable PDEs)?
\end{itemize}

\section{Nondegenerate singular points}
\label{section:NondegeneratePoint}

A priori, most singular points of integrable systems are \emph{nondegenerate} in a natural sense. Intuitively, nondegeneracy means that the linear parts of the vector fields in question are independent and generic, i.e. diagonalizable, and the homogeneous parts of the first integrals are also nondegenerate. See, e.g., \cite{Zung_Integrable1996,Zung_Nondegenerate2015} for formal definitions, which involve Cartan subalgebras. 

Any Hamiltonian system with 1 degree of freedom on a symplectic surface is automatically integrable, with its Hamiltonian function as first integral. Real functions of 2 variables have two types of nondegenerate singular points, called \emph{elliptic} ($H = x^2 + y^2 + const.$)
and \emph{hyperbolic} ($H = xy + const.$). For example, the stable equilibrium point of a pendulum is elliptic, while its unstable equilibrium point is hyperbolic. The spherical pendulum is an example of 2 degrees of freedom integrable system, and its unstable equilibrium point is a nondegenerate singular point of another type, called \emph{focus-focus}.

One may also look at the above three basic types of singularities as follows: the spectrum of a real linear Hamiltonian vector field is symmetric to both the real axis and the imaginary axis, i.e. it comes in pairs of opposite real numbers $\pm a$ (the hyperbolic components), pairs of opposite imaginary numbers $\pm ib$ (the elliptic components), and quadruples of complex numbers $\pm a \pm ib$ (the focus-focus components).

Williamson \cite{Williamson_NF1936} gave a classification of  
linear integrable Hamiltonian systems, and Vey
\cite{Vey_NF1978} in 1978 showed that any analytic integrable Hamiltonian system near a nondegenerate singular point is locally \emph{geometrically linearizable}. It means that there is a local canonical coordinate system $(x_i,y_i)$ and an $n$-tuple of functions $f_1,\hdots,f_n$ of the following types:
\begin{enumerate}
\item Elliptic: $f_i (x,y)= x_i^2 + y_i^2$,
\item Hyperbolic: $f_i (x,y)= x_iy_i$,
\item Focus-focus pairs:  $f_i(x, y) = x_iy_{i+1} - x_{i+1}y_i$, $f_{i+1} (x,y) = x_iy_i + x_{i+1}y_{i+1}$,
\item Regular: $f_i (x,y) = y_i$,
\end{enumerate}
such that the local level sets of the system are the same as the local level sets of $(f_1,\hdots, f_n)$. If we denote by $k_e,k_h,k_f$ and $r$ the number of elliptic, hyperbolic, focus-focus, and regular components, respectively, then $r+k_e+k_h+2k_f = n$; $(k_e,k_h,k_f)$ is called the \emph{Williamson type} of the nondegenerate singular point, and $r$ is its rank. 

The smooth version of Vey's theorem is also true, though the proof is much more tedious than in the analytic category. 
The hyperbolic 1-degree-of-freedom case was proved by Colin de Verdière and Vey \cite{ColinVey_Isochore1979} in 1979. The general case 
was studied by Eliasson in his PhD thesis \cite{Eliasson_Thesis1984} in 1984, with some details worked out in the PhD thesis of Miranda \cite{Miranda_Thesis2003} in 2003. The purely elliptic case was treated in detail by Eliasson \cite{Eliasson_NF1990} in 1990, and another proof method was given by Dufour and Molino \cite{DufourMolino_AA1990}. Chaperon \cite{Chaperon_Focus2013} and V\~u Ng\d{o}c and Wacheux \cite{SanWacheux_Focus2013} gave new simple proofs for the focus-focus case. The extension of the geometric linearization theorem to the neighborhood of a compact nondegenerate singular orbit was obtained by Eva Miranda and me in \cite{MirandaZung_NF2004}.

In my 2015 paper \cite{Zung_Nondegenerate2015} I proved that the geometric linearization theorem also holds for analytic integrable non-Hamiltonian systems. 
The smooth non-Hamiltonian case is much more tricky. 
We have a conjecture that every nondegenerate singularity
of a smooth integrable non-Hamiltonian system is smoothly geometrically linearizable, but so far we have proofs only for partial cases, see \cite{Chaperon_Forgotten2013,Maksymenko_Center2010,Zung_NonHamiltonian2016,Zung_Orbital2017,ZungMinh_2D2013,ZungMinh_nActions2014}.

\section{Liouville torus actions near singularities}

In 1989, using topological arguments, I proved the following theorem \cite{Zung_Bott1990},
which is the first of a series of results on the existence of torus actions around singularities of integrable systems: 

\emph{If $L$ is a compact hyperbolic singular level set of rank 1 of an integrable Hamiltonian system with 2 degrees of freedom, then in a neighborhood of $L$ there is a locally free Hamiltonian $\mathbb{T}^1$-action which preserves the system.} 

The general idea is as follows: near a regular level set,
the rank of $(X_1, \hdots,X_p)$ (i.e. the dimension of the tangent vector subspace spanned by these vector fields at a point) is equal to $p$ everywhere, and we have a free $\mathbb{T}^p$ action which preserves the system. At singularities, the rank drops, but we can still define the biggest torus action that preserves the system, and we  call it the \emph{Liouville torus action} near the singularity. The main question is: how big is this Liouville torus action at a given singularity? Intuitively, the following statement must be true:

\emph{The Liouville torus action is transitive on every compact orbit of the system, and its dimension is at least the rank of the singularity.} 

For nondegenerate singularities, the above statement is a theorem proved in my PhD thesis \cite{Zung_Integrable1996} using basically the same topological arguments as in \cite{Zung_Bott1990}. I did it for Hamiltonian systems in \cite{Zung_Integrable1996} but the same arguments also apply to non-Hamiltonian systems. For degenerate singularities, it is intuitively also true,
but rigorous theorems about the degenerate require some additional 
conditions, such as the finiteness condition 
\cite{Kudryavtseva_Toric2022,KudryavtsevaMartynchuk_Circle2021, Zung_CorankOne2000,Zung_Focus2002,Zung_Toric2003}.

The transitivity of Liouville torus actions on compact singular orbits is very important because it allows us to reduce the study of singularities of arbitrary rank to the case of rank 0, i.e. singularities that contain fixed points of the system. There are also some other reasons why Liouville torus actions near singularities are important. 

In the Hamiltonian case, Liouville torus actions are automatically Hamiltonian, and they give us (partial) action-angle variables \cite{Zung_Integrable1996}. They are also related to the monodromy of the system 
(see Section \ref{section:Monodromy}). 

Near a singular level set of rank $r$ and Williamson type $(k_e,k_h,k_f)$, the rank of the Liouville torus action will be $r + k_e + k_f$ \cite{Zung_Integrable1996}. In particular, each elliptic component contributes a $\mathbb{T}^1$ action (the circle action around the elliptic singular point), and each focus-focus component also contributes a circle action. The Liouville
$\mathbb{T}^{r+k_e+k_f}$-action will not be locally free if $k_e+k_f > 0$, but it contains a locally-free Hamiltonian 
$\mathbb{T}^{r}$-action. 

By doing \emph{symplectic reduction} with respect to a locally-free Hamiltonian $\mathbb{T}^{r}$-action near a singular level set of rank $r$ in an integrable Hamiltonian system with $n$ degrees of freedom, we can reduce our system to an 
$r$-dimensional family of integrable Hamiltonian systems with
$n-r$ degrees of freedom, which contains a singular level set of rank 0. This way, the study of rank $r$ singularities can be reduced to the study of $r$-dimensional families (unfoldings) of rank 0 singularities. 

For example, take the singularity $f(x,y) =x^2 + y^{3}$ of a function of 2 variables. (It is called a cusp, or $A_2$ singularity in the classification of Arnold). It is degenerate, but appears generically in 1-dimensional families (with a universal unfolding of the type $f(x,y, a) =x^2 + ay + y^{3}$), and that's why cusp singularities of rank 1 appear generically in integrable Hamiltonian systems with at least 2 degrees of freedom, see \cite{Zung_CorankOne2000, Zung_HDR2001, Kudryavtseva_An2025}.  

\section{Decomposition of nondegenerate singularities}

Since ancient times, philosophers and scientists have tried to divide the world into elementary components. That is how we get the atoms, the elementary particles, the light color spectrum, and also the ``four elements'' and the ``five elements'' theories. Note that the five elements are not elementary 
components of matter, but rather elementary dynamical blocks: metal means \emph{periodic},
water means \emph{transitive}, wood means \emph{expansive}, fire means \emph{hyperbolic}, earth means \emph{consolidative},
and most dynamical systems in the universe can be thought of as a combination of these blocks. 

In Section \ref{section:NondegeneratePoint}, we have seen that every nondegenerate singular point of an integrable Hamiltonian system can also be decomposed geometrically into a bunch  of three basic types of singular components, namely elliptic, hyperbolic and focus-focus, plus regular components. But that result is purely local. What about semi-local, i.e. near a nondegenerate singular level set?
The answer is yes \cite{Zung_Decomposition1995,
Zung_Integrable1996}: 

\emph{Every semi-local nondegenerate singularity 
of a proper integrable Hamiltonian system admits a topological decomposition into an almost-direct product of semi-local elliptic, hyperbolic, focus-focus and regular components}. 

``Semi-local'' here means a singular level set together with a tubular neighborhood around it; ``proper'' means that the first integrals form a proper map. 

This topological decomposition theorem is one of the main results of my PhD thesis defended in 1994 in Strasbourg under the supervision of Michèle Audin; it was announced in \cite{Zung_Decomposition1995}, with a detailed proof in \cite{Zung_Integrable1996}. The monograph by Bolsinov and Fomenko \cite{BolsinovFomenko_Integrable2004} on integrable Hamiltonian systems gives a detailed exposition of this decomposition theorem in Chapter 9, with an improved, easier to understand proof. 

I still remember a story leading to this decomposition result. 
When I was a student in Moscow, once I went to a seminar led by Dmitri Anosov (of the Anosov flow fame) and Alexandr Stëpin (who was also my functional analysis professor). The speaker 
talked about new results of Lerman and Umanskii on the topological description of \emph{saddle-saddle singularities}, i.e. hyperbolic singularities of rank 0 of integrable Hamiltonian systems with two degrees of freedom. They proved that, up to topological equivalence there are four different saddle-saddle singularities with one fixed point, and gave a detailed topological description of each case \cite{LermanUmanskii_Classification1994, LermanUmanskii_Book1998}. When I was in that seminar, I was a bit frustrated, because their topological description was too complicated for me and I could not understand it. 

Around 1990, Alexey Bolsinov \cite{Bolsinov_Calculation1991}
also studied saddle-saddle singularities, from the point of view of Fomenko–Zieschang invariants \cite{FomenkoZieschang_Integrable1990}, and showed that up to homeomorphisms there are exactly 39 different saddle-saddle singularities with 2 fixed points, thus extending the results of Lerman and Umanskii. The list obtained by Bolsinov and the combinatorics behind it 
is of course quite involved.  

I somehow observed that saddle (corank-1 hyperbolic) singularities often have non-trivial discrete symmetries. For example, the simplest one (the figure 8) has a rotational $\mathbb{Z}/2\mathbb{Z}$ involution. By taking the direct product of 2 saddle singularities and dividing this product by a finite symmetry group that acts diagonally and freely, one can construct a lot of different saddle-saddle singularities, and it turns out that all the 4 different cases of Lerman and Umanskii can be obtained this way easily. This was the first hint for me that \emph{all} nondegenerate singularities of integrable Hamiltonian systems are almost direct products.

My second hint came from the topological study of integrable geodesic flows on multi-dimensional tori and spheres \cite{Zung_TorusSphere1996}, where I observed that their singularities are also direct products. Two hints were enough to formulate a conjecture. Philosophically, since the conjecture is so natural and beautiful, it must be somehow true, at least under some reasonable additional conditions.

Indeed, there is a subtle additional condition, called the \emph{non-splitting condition}, which is imposed as part of the nondegeneracy condition near a singular level set, and which is a necessary condition in  the decomposition theorem. 
Analytic systems will automatically satisfy the non-splitting condition, but one can construct ``wild'' smooth integrable systems which do not satisfy this condition. 

The decomposition theorem is not a classification theorem for nondegenerate singularities but a tool to classify them. This topological classification problem has been extensively studied by Lerman, Umanskii \cite{Lerman_3D2000, LermanUmanskii_Classification1994, LermanUmanskii_Book1998} and Fomenko's school, see, e.g., the papers by
A. Bolsinov, A. Oshemkov, V. Matveev, M. Tuzhilin, I. Kozlov \cite{BolsinovMatveev_Nondegenerate1998,BolsinovOshemkov_Singularities2006,
Oshemkov_Classification2010,Oshemkov_Saddle2011,OshemkovTuzhilin_Saddle2018,
KozlovOshemkov_SaddleFocus2020} and references therein. 

The topological decomposition theorem gives a simple topological
description of nondegenerate singularities of integrable Hamiltonian systems, but it says nothing about how to find,
or to construct, a given nondegenerate singularity in a physical model. This question about realizing singularities and other topological invariants in concrete physical models has been actively studied by Fomenko and his students and collaborators. In particular, in recent years they studied integrable billiards and billiard books, which give rise to all kinds of interesting singularities and topological invariants, see the survey by Fomenko and Vedyushkina \cite{FomenkoVedyushkina_Billiards2023} and references therein. 

\section{The monodromy}
\label{section:Monodromy}

After throwing out the singular level sets from a proper integrable system, i.e. assuming that the ambient manifold $M$ of an integrable system contains only regular points, we get a fibration on $M$ whose fibers are Liouville tori. 
Denote the base space of this fibration by $\mathcal{B}$, we have a projection $proj: M \to \mathcal{B}$, whose preimage of each point is a Liouville torus. 

In his 1980 paper \cite{Duistermaat_AA1980}, Duistermaat pointed out that the \emph{monodromy} of the Liouville torus fibration of an integrable Hamiltonian system may be non-trivial, and it
is an obstruction to the existence of global action-angle variables. Since then, mathematicians and physicists observed and calculated the nontrivial monodromy for a lot of different systems, including the Lagrange top, the hydrogen atom in crossed fields, 
the Jaynes--Cummings model, etc., see
e.g. the survey article by Martynchuk, Broer, Efstathiou
\cite{MBE_Monodromy2021} and references therein. 

It turns out that
all these systems with non-trivial monodromy observed in physics contain a focus-focus singularity, and every time there is a focus-focus singularity the monodromy is automatically non-trivial. And since focus-focus singularities are one of the three basic types of 
singularities of integrable Hamiltonian systems, it is no wonder that so many systems have non-trivial monodromy. For example, every time you have an unstable equilibrium and a
circle (rotational) symmetry, then you probably have a focus-focus singularity. 

Even though the first authors who studied monodromy of integrable systems used analytic tools to calculate it by hand, the reason for non-trivial monodromy around a focus-focus singularity is quite simple and purely topological: two focus-focus singularities (of integrable Hamiltonian systems with 2 degrees of freedom) are homeomorphic if and only if they contain the same number of focus-focus singular points, and so the monodromy is completely determined by this number. From a purely topological point of view, this result was known to Matsumoto \cite{Matsumoto_Torus1989}. It is also related to \emph{elliptic fibrations} in complex algebraic geometry (a complex elliptic curve is a real 2-dimensional torus), and to the so-called \emph{Picard--Lefschetz formula} for the monodromy around a singular point of a holomorphic function. (Take $f(x,y) = xy$ on $\mathbb{C}^2$. Then the real part and the imaginary part of $f$ are the first integrals of a focus-focus singularity with respect to the real symplectic form which is the real part of $dx\wedge dy$).

As part of my PhD thesis work, I wrote a small article 
\cite{Zung_Focus1997}, accepted in 1994 and published in 1997,
with a simple topological description of focus-focus singularities and the following monodromy formula as a corollary:

\emph{The monodromy matrix around a focus-focus singular level set with $k$ focus-focus singular points is $\begin{pmatrix}
1 & k \\ 0 & 1 \end{pmatrix}$}.

Independently, V. Matveev \cite{Matveev_Integrable1996} also obtained the same formula. The case with just one singular point was obtained earlier by Lerman and Umanskii \cite{LermanUmanskii_Classification1994}.

There are actually three different approaches to the monodromy, and each of them has its advantages:
\begin{enumerate}
\item \emph{Integral affine approach}, via the integral affine structure on the base space
of the Liouville torus fibration.
\item \emph{Cohomological approach}, via (co)homologies of the level sets.
\item \emph{Toric approach}, via circle actions.
\end{enumerate}

The first approach involves action-angle variables. Action variables can be viewed as coordinate systems on the base space
$\mathcal{B}$ of the Liouville torus fibration. When we change from one set of action-angle variables to another, the action variables are changed by an integral affine transformation (i.e. an element of 
$GL(n,\mathbb{Z}) \ltimes \mathbb{R}^n$), and so the base space
$\mathcal{B}$ is equipped with a natural \emph{integral affine structure} given by the integrable system. An integral affine structure is locally flat, but its monodromy (which is a homomorphism from the fundamental group of  $\mathcal{B}$ to the group of integral affine transformations) may be nontrivial. From this symplectic and affine point of view, the monodromy is related to \emph{Duistermaat--Heckman localization formulas}, because near a focus-focus singularity we have a Hamiltonian circle action, see \cite{Zung_Focus2002}.

This integral affine approach is especially important for the study of quantization. In particular, 
V\~u Ng\d{o}c San \cite{San_Monodromy1999,San_Focus2000,San_Semiclassical2006} carried out an extensive study on the geometric and semi-classical quantization of integrable systems near focus-focus singularities, in relation with the phenomenon of \emph{quantum monodromy} which leads to the \emph{nonexistence of global quantum numbers} in many quantum mechanical systems. Since then, the phenomenon of quantum monodromy was observed in many concrete physical systems, with several articles published in Physical Review Letters, see e.g. \cite{Cushman_CO2Molecule2004,DullinWaalkens_Spectrum2018,Winnerwisser_QuantumMonodromy2005}.

In the second approach, we look at the bundle over $\mathcal{B}$, whose fibers are the first (co)homology groups of the Liouville tori. On this bundle we have a natural locally flat connection called the \emph{Gauss--Manin} connection, and the monodromy of this locally flat connection is our monodromy. This approach is purely topological, does not need any symplectic structure or Hamiltonian structure. The proof given in
\cite{Zung_Focus1997} of the monodromy formula follows this second approach. 

In the third approach, we don't need to throw out the singularities, i.e. $M$ can contain singular level sets, and $\mathcal{B}$ is no longer a regular manifold but rather a \emph{stratified manifold} in general. Over each open subset $U$ of $\mathcal{B}$
we define $\mathcal{R}_U$ to be the set of all circle actions in the preimage of $U$ in $M$ which preserve the system. It is easy to see, due to integrability, that all these circle actions commute with each other, and form a free Abelian group. Together, all these free Abelian groups $\mathcal{R}_U$ form a \emph{sheaf of free Abelian groups} over the level set space $\mathcal{B}$, and the rank of the stalk of this sheaf at each point of $\mathcal{B}$ is exactly the dimension of the Liouville torus action around the corresponding level set. In \cite{Zung_Integrable2003} we call this sheaf the \emph{affine monodromy sheaf}.
It contains all the information of the monodromy in the sense of Duistermaat, and much more, because the sheaf is also defined at singular points. 

This affine monodromy sheaf allows us to define the
\emph{Chern class}, which lies in its second cohomology, $c \in H^2(\mathcal{B},\mathcal{R})$. It is a 
global topological invariant of the system which generalizes the Chern class defined by
Duistermaat \cite{Duistermaat_AA1980} to the general case with singularities. In \cite{Zung_Integrable2003} 
we also defined a so-called \emph{Lagrangian-Chern class}, which is a global \emph{symplectic} invariant
of the system. These two characteristic classes play key roles in the theory of topological and symplectic
invariants of integrable Hamiltonian systems, as well as the theory of geometric construction of integrable systems ``from the base space up'' via the so-called integrable surgery \cite{Zung_Integrable2003}. 

Notice that the second and third approaches work well for systems that are integrable in non-Hamiltonian sense
\cite{CushmanDuistermaat_NonHamiltonian2001,Zung_Focus2002}, while the first approach is specific to the Hamiltonian case. The integral affine structure around the focus-focus point on the level set space in the
Hamiltonian case not only has non-trivial monodromy, but it also has a \emph{convexity property}. 
The problem of local and global convexity of integrable Hamiltonian systems with elliptic and focus-focus singularities was extensively studied in a paper by Ratiu, Wacheux and me \cite{RWZ_ToricFocus2023}, where they also observed amusing phenomena such as \emph{black holes} and \emph{white holes} on locally convex singular integral affine manifolds. 

Among remarkable recent developments in the topic of monodromy, one may mention the \emph{scattering monodromy} (for scattering systems), and the \emph{fractional monodromy}, see \cite{MBE_Monodromy2021}
and references therein. It seems to me that the theory of fractional monodromy, first studied by
Nekhoroshev, Sadovskii and Zhilinskii \cite{NSZ_Fractional2002}, is very closely related to the above third approach to monodromy and the Chern class, though it seems that nobody has carried out the comparison yet.

\section{Normal forms near singular points}

In Section \ref{section:NondegeneratePoint}, we said that
all nondegenerate singular points of analytic integrable systems admit a geometric linearization, analytically. 
But what about the more general case of a singular point of an analytic integrable system which is not necessarily
nondegenerate, or when we don't even know if the system is integrable?

The study of local behavior of singular points of dynamical systems goes back to Poincaré \cite{Poincare_Mecanique1892}
and Dulac \cite{Dulac_NF1912} for general systems, and Birkhoff \cite{Birkhoff_Book1927} for Hamiltonian systems, by the method of step by step elimination of all eliminable terms in the Taylor series expression of a vector field using successive changes of the coordinate system. In the end, by composing all these coordinate changes, we get a final coordinate system in which the vector field will have the form
$$ X = X_{\text{linear}} + X_{\text{non-eliminable nonlinear terms}},$$
called the \emph{normal form}. The non-eliminable terms are 
\emph{resonant terms}; they depend on the resonances of the linear part of $X$. In particular, if the linear part of $X$ is non-resonant, then there are no resonant nonlinear terms, the normal form of $X$ is just a linear vector field, and so any nonresonant vector field is formally linearizable \cite{Poincare_Mecanique1892}.

Hamiltonian vector fields are very resonant from the point of view of general vector fields: if $\alpha$ is an eigenvalue, then $-\alpha$ is also automatically an eigenvalue, and we have the auto-resonance relation $\alpha + (-\alpha) = 0$. That is why we cannot linearize a Hamiltonian vector field in general; its normal form will almost always contain resonant nonlinear terms. The best we can hope for is a kind of geometric linearization like what happens to nondegenerate singular points of integrable Hamiltonian systems. Actually, Birkhoff \cite{Birkhoff_Book1927} showed that if a Hamiltonian vector field at a singular point has no other resonance relations than the auto-resonances $\alpha + (-\alpha) = 0$, then it can be formally geometrically linearized by a canonical change of coordinate. 

Notice that, since the above-mentioned normalization maps are obtained by composing an infinite sequence of step by step coordinate changes, they are only \emph{formal} maps in general, not necessarily convergent (locally analytic), and the normal forms are also only formal in general, not necessarily convergent. 

The question of convergence of a Poincaré--Birkhoff normalization is a very hard question, which involves the notoriously difficult problem of \emph{small denominators}: at each step of the normalization process, you have to solve a cohomological equation whose solution involves the division by a denominator; if those denominators are too small then your final solution will have too big coefficients and will be divergent. 

Siegel in his 1952 paper \cite{Siegel_NF1952} came up with a \emph{Diophantine condition} on the eigenvalues which allows to tame the small denominators and ensure the convergence of the normalization. Around 1970 Bruno \cite{Bruno_NF1971} found an ``optimal'' Diophantine condition (much weaker than Siegel's condition), now called \emph{Bruno condition}, and could show the convergence of normalization of vector fields satisfying his Diophantine condition by Newton's fast convergence method. See also \cite{Bruno_Book1989,SiegelMoser1971}. 

Now, if we have integrability, then maybe we don't need any Diophantine condition, and the system still admits a convergent normalization? This question was studied by many people. In particular, for integrable Hamiltonian systems, Ito \cite{Ito_Birkhoff1989} in 1989 showed that the answer is yes for \emph{nonresonant} singular points. (Note that the nonresonance condition is much easier to check than the nondegeneracy condition, because it is about just the original Hamiltonian function and says nothing about the other first integrals). A few years later,
Ito \cite{Ito_Birkhoff1992} and then Kappeler, Kodama and Némethi
\cite{KKN_Birkhoff1998} showed that the answer is also yes for singular points with a \emph{simple resonance} (i.e. just one nontrivial resonance relation). Then I kind of settled the question in the integrable Hamiltonian case by showing the
following theorem \cite{Zung_Birkhoff2005}:

\emph{Any singular point of any analytic integrable Hamiltonian system admits convergent normalization}.

The story surrounding the article \cite{Zung_Birkhoff2005} is also quite amusing and worth telling.   

In 2000 I accepted to give a master course on Hamiltonian systems. As part of the course, I wanted to talk about local normal forms. But I never really studied local normal forms before that. So I read some books, including the one by Arnold \cite{Arnold_ODE1988}, to understand it myself so that I could teach it to the students. But the book chapters that I read were very difficult for me to understand, and again I was quite frustrated. So I tried to find a way to understand it myself, and one day I came up with a very simple statement that could not be found in any book: 

\emph{The normalization of an analytic vector field around a singular point is equivalent to the linearization of an intrinsic associated torus action at that singular point}. 

The above statement is almost obvious for people who really know about local normal forms (see, e.g., \cite{Zung_Poincare2002,Zung_Birkhoff2005} for precise statements and proofs), but it completely changed my view on local normalizations. We know by Bochner 
\cite{Bochner_Linearization1945} that an arbitrary action of a compact Lie group with a fixed point can be linearized by a simple averaging formula, which works in the smooth case, the analytic case, and the formal case as well. That is why, philosophically, any analytic vector field can be normalized à la Poincaré--Birkhoff: just take its associated torus action, linearize it, and voilà, we have a normalization for the vector field. 

In general, determining the associated torus action is more or less as complicated as the construction of the normalization itself, and this torus action will be only formal and not necessarily analytic, because the normalization of the vector field is also only formal in general. However, the integrable case is completely different, because, thanks to Liouville tori, we know intuitively that there are analytic tori if the system is analytically integrable. 

Guided by this toric idea, I actually proved in \cite{Zung_Birkhoff2005} that the associated torus action of a singular point of an integrable analytic Hamiltonian system is analytic, by using topological approximation methods not far from my first paper \cite{Zung_Bott1990}. The proof also involves  Łojasiewicz inequalities, holomorphic extensions, and Hironaka's desingularization theorem, but still it is a short geometric proof, which does not need the heavy analytic machinery used in the other papers on the subject. 

My first submission of the paper \cite{Zung_Birkhoff2005} to a journal was rejected. Apparently, the referee didn't take it very seriously. But I believed that my result was so beautiful, it must deserve a very good journal, so I rewrote the paper and sent it to the Annals of Mathematics. I waited, and waited, for more than a year, and did not hear back from the journal, so I wrote an email to John Mather just to complain about the ``mishandling'' of my paper. To my surprise, shortly after my complaint, the paper was accepted, but it had to wait a few years before getting published in 2005. By the way, Jean-Claude Sikorav helped me with a holomorphic extension lemma in \cite{Zung_Birkhoff2005}, and I am very thankful to him for that. 

Shortly after writing \cite{Zung_Birkhoff2005}, I realized that my result applies to integrable non-Hamiltonian systems as well, so I wrote another short paper \cite{Zung_Poincare2002} about the non-Hamiltonian case. It was quickly accepted and published long before \cite{Zung_Birkhoff2005}, and it saved my day: in 2002 I applied for a professor position in Toulouse, and without 
\cite{Zung_Poincare2002} being accepted I would not have gotten my position. 

Recently, inspired by the results that I learned from Xiang Zhang's book 
\cite{Zhang_Book2017}, I proved the following theorem \cite{Zung_Rational2025}, which is a significant improvement of the results obtained
in \cite{Zung_Poincare2002,Zung_Birkhoff2005}:

\emph{Any local meromorphically integrable analytic vector field $X$ on $(\bbK^n,0)$, where $\bbK = \bbR$ or $\bbC$, with $X(0) = 0$, admits a local analytic Poincaré--Birkhoff
normalization near $0$.}

Here, meromorphic integrability (in \cite{Zung_Rational2025} it is called rational integrability) means that the first integrals and the commuting vector fields in question are meromorphic and not necessarily analytic. 

The related problems of normal forms of systems that admit first integrals and commuting vector fields, which may be formal or meromorphic and not necessarily analytic, were treated by many authors. Some remarkable references for me are
Bambusi--Cicogna--Gaeta--Marmo  
\cite{BaCiGaMa}, Bruno, Cicogna and Walcher 
\cite{BrWa,CiWa}, Stolovitch \cite{Stolovitch-IHES,Stolovitch-Cartan}, Walcher \cite{Walcher_NF1991,Walcher_Poincare2000}, Zhang \cite{Zhang_Book2017}, and very recently a preprint by Romanovski and Walcher 
\cite{RomanovskiWalcher_NF2025}. Let me just mention a few ideas of these authors here: 

First, one can combine formal integrability (formal first integrals and commuting vector fields) together with some appropriate Diophantine conditions to get analytic normalization for the whole system. Second, there are very good systems which admit only meromorphic instead of holomorphic first integrals, so one should include meromorphic first integrals in the study. Third, Newton's fast convergence method can be applied to a whole family of commuting vector fields (instead of just one vector field) in order to study their simultaneous normalization. 

\section{Obstructions to integrability}

Since the works of Bruns, Poincaré, Kowalevski, Painlevé, Siegel
\cite{Bruns_FirstIntegral1887,Poincare_Mecanique1892,Kowalevski_Rigid1889, Painleve_Uniforme1900, Siegel_Integral1941, Siegel_NormalForm1954}
and other people, we know that most systems are not integrable, for local analytical reasons. However, to show the integrability or non-integrability of a concrete given system is often a highly non-obvious problem.

In 1982 Ziglin \cite{Ziglin_Branching1982} made a breakthrough in the algebraico-analytic study of non-integrability by relating the existence of additional first integrals of a given Hamiltonian system to the invariants of the \emph{monodromy group} of the \emph{variational equation} along a particular solution. Since this monodromy group can often be calculated algorithmically, Ziglin's result gives an effective way to prove the nonintegrability of many concrete Hamiltonian systems. Other mathematicians then realized that the monodromy group of Ziglin is part of a more general theory called the \emph{differential Galois theory}.  

Before dying at the age of 20, \'Evariste Galois invented the \emph{Galois theory} of automorphism groups, now called \emph{Galois groups}, of algebraic extensions of fields, which completely revolutionized algebra. Picard and Vessiot observed that the Galois theory can be naturally extended to the case of \emph{differential fields}, i.e. fields equipped with a derivation operation, and this extension can be used for the study of linear differential equations. Kolchin 
\cite{Kolchin_Galois1973} and other people rigorously established the \emph{Galois correspondence} in Picard-Vessiot theory and developed methods to compute the differential Galois groups,
see, e.g., \cite{DreyfusWeil_Galois2022} and references therein. 

General dynamical systems are nonlinear, but along each particular solution of the system we can talk about the \emph{variational equations}; these are linear (they live in some jet bundles over the given solution), and we can apply the Picard-Vessiot theory to them. There is also a nonlinear version of the differential Galois theory due to Malgrange \cite{Malgrange_Groupoid2001} which is called \emph{Galois groupoids} and bypasses the variational equations formalism.  

I have a great friend in Toulouse named J.-P. Ramis, who is famous for his work in complex differential equations, dynamical systems and differential Galois theory, and he was also the first person who wrote the natural operations in D-module theory.
In the 1990s Ramis started working with other mathematicians on a theory of differential Galois obstructions to integrability, now known as \emph{Morales--Ramis} or
\emph{Morales--Ramis--Sim\'o theory}. The main theorem of 
Morales--Ramis--Sim\'o \cite{MoralesRamis_Galois2001,MRS_Galois2007} is the following: 

\emph{If a meromorphic Hamiltonian system is meromorphically integrable, then the differential Galois group of the variational equation of any order along any solution is virtually Abelian.} 

There is an interesting paper by G. Casale
\cite{Casale_Galois2009} which recovers Morales--Ramis--Sim\'o theorem from Malgrange's Galois groupoids
\cite{Malgrange_Groupoid2001}. 

I often chatted with J.-P. Ramis, and learned about his differential Galois work with J. Morales and C. Sim\'o. I also knew that, from the point of view of normal form theory,
Hamiltonian and non-Hamiltonian systems can be treated in a unified way, without worrying about the symplectic structure.
So, naturally, I thought that the theorem of Morales--Ramis--Sim\'o should 
also be true for non-Hamiltonian systems as well. It turns out to be really the case, and my former student M. Ayoul and I
wrote a short paper in 2010 about it \cite{AyoulZung_Galois2010}:

\emph{In a meromorphic dynamical system is meromorphically integrable (in the non-Hamiltonian sense), then the differential Galois group of the variational equation of any order along any solution is virtually Abelian.} 

Our proof of the above theorem is based on a simple trick called the \emph{cotangent lift}, which turns any dynamical system into a Hamiltonian system:
for any vector field $X$ on a manifold $M$ there is a natural fiber-wise linear function $H_X$ on the cotangent bundle $T^*M$ associated to it (it is just the coupling of covectors with $X$). The Hamiltonian vector field of $H_X$ is called the \emph{cotangent lift} of $X$, and its restriction to the zero section of $T^*M$ is nothing but $X$. We have the following almost trivial theorem about cotangent lifting of an integrable non-Hamiltonian system:

\emph
{If $(X_1,\hdots,X_p,F_1,\hdots,F_q)$ is an integrable system on a manifold $M$ of dimension $m=p+q$, then the $m$-tuple of functions $(H_{X_1},\hdots,H_{X_p},proj^*F_1,\hdots, proj^*F_q)$, where $proj^*$ means the pull-back by the projection map 
$proj: T^*M \to M$, form the momentum map (commuting first integrals) 
of an integrable Hamiltonian system on $T^*M$.}

If the original system is integrable in the non-Hamiltonian sense, then the lifted system is an integrable Hamiltonian system, therefore the differential Galois groups of the lifted system are virtually Abelian according to 
Morales--Ramis--Sim\'o. On the other hand, the cotangent lift is a tautological map, it does not create any essential new information, therefore, the field extensions given by the 
cotangent lifted system are the same as the field extensions given
by the original system. Hence, the differential Galois groups of the original system are the same as those of the lifted system, and so they must also be virtually Abelian. QED. 

The above simple proof of course relies on the heavy work already done by Morales--Ramis--Sim\'o, but it shows that, even though Morales, Ramis and Sim\'o used the Hamiltonian nature of the system in their proof, these Hamiltonian conditions are in fact superfluous, and one should be able to write another direct proof
of their theorem without using any Hamiltonian or symplectic condition. 

A side note: the cotangent lift is not ``black magic'', but something very natural from the point of view of differential operators. In fact, functions can be considered as differential operators of order 0 (multiplication with them), while vector fields are differential operators of order 1. The commutativity relations among the vector fields and the first integrals mean that their corresponding differential operators commute,
which in turn implies that the symbols of these operators, which are functions on the cotangent space, commute as well. 
And those symbols are the Hamiltonian functions of our lifted system. 

The differential Galois theory is a
very powerful tool which has been used by many authors in their study of non-integrability of a lot of different Hamiltonian and non-Hamiltonian systems. There are probably hundreds of recent research works on non-integrability of concrete systems via differential Galois groups,
I will cite here just a few of them: Morales' book with many non-integrable potentials \cite{Morales_Galois1999}, homogeneous Newton systems \cite{MaciejewskiPrzybylska_Galois2009}, finance systems \cite{Szuminski_Finance2018}, 
pilot-wave hydrodynamics \cite{Day_PilotWave2023}, the restricted 3-body problem \cite{Yagasaki_3Body2024}, memristor systems \cite{ZXQ_Memristor2026}, etc.

Besides the above-mentioned algebraico-analytic obstructions to integrability, mathematicians are also interested in \emph{topological obstructions}, either (semi)local (due to a particular topological behavior of the system in some domain), or global (due to the global topological properties of the ambient manifold which does not allow any system on it to be integrable). 

Intuitively, integrable systems must have zero entropy and tame global topology. Smale's horseshoe 
\cite{Smale_Horseshoe1967} and Lorenz's butterfly \cite{Lorenz_Butterfly1963}
are examples of systems that contain chaotic subsystems (``strange attractors'') of positive entropy, and therefore they are non-integrable.  Melnikov's method \cite{Melnikov_Center1963} for showing obstructions to integrability,
further developed by Bolotin \cite{Bolotin_Nonintegrable1986},
Robinson \cite{Robinson_Horseshoe1988}, Koiller
\cite{Koiller_Melnikov1990} and other people, uses topological arguments related to the phenomenon of \emph{splitting of separatrices} of a singularity under perturbations. Using Melnikov's method, in \cite{BauZung_NearIntegrable1997} I also obtained
a result concerning the non-integrability of perturbations of
an integrable system with nondegenerate fixed points. By the way, 
I created a fictitious coauthor Tit Bau in \cite{BauZung_NearIntegrable1997} by putting together the nicknames
of my wife and our first child who was born just before the preparation of that article. 

Concerning global topological obstructions to integrability, the first important result is probably due to Kozlov who showed that a natural Hamiltonian system whose configuration space is a surface of genus at least 2 cannot admit any additional analytic first integral (see \cite{Kozlov_Integrable1983} and references therein). Taimanov showed that the fundamental group of a compact manifold with an integrable geodesic flow must have an almost abelian fundamental group (see \cite{Taimanov_Integrable1995} and references therein). Paternain showed that
if the singularities of an integrable system are ``tame''
then its topological entropy is zero (see \cite{Paternain_Geodesic1999} and references therein). 
Smooth integrable systems with positive entropy were constructed by Butler, Paternain, Bolsinov and Taimanov
(see \cite{ButlerPaternain_Magnetic2008, BolsinovTaimanov_Geodesic2000} and references therein), 
but their systems are only smoothly but not analytically integrable, with very wild singularities.

\section{Toric conservation principle}
\label{section:AA}

The tori, in the sense of Abelian Lie groups and algebras, play an  indispensable role in mathematics. For example, to classify compact and algebraic groups and their representations, one will need a Cartan torus. This special role of the tori probably comes from the fact that they often appear naturally as double commutants: take an element $X$ in an algebra,
denote by $C(X)$ the set of all elements which commute with $X$ ($C(X)$ contains $X$ because $X$ commutes with itself), and denote by $T(X)$ the set of all elements that commute with all elements of $C(X)$. $T(X)$ is called the \emph{double commutant} of $X$; it is a subset of $C(X)$, and is automatically commutative, and its
semisimple (diagonalizable) part is a torus. The Liouville torus actions, and the formal torus actions associated to singular points of dynamical systems mentioned earlier in this paper, can be constructed this way. In analytic real or complex categories, maybe $T(X)$ is not compact, but we can take the compact part of the complexification to ensure that our torus becomes compact, and then call it the \emph{associated torus} of $X$. 

Based on some previous positive results, in the 2010s I came up with the following general toric conservation principle:

\emph{Anything that is preserved by a dynamical system is also preserved by its associated torus actions}.

Here, the word ``anything'' can mean a lot of different things: a vector field, a function, a tensor, a conformal structure, a section of a natural vector bundle, a differential operator, etc. 

The above \emph{toric conservation principle} is not just one theorem, but a series of different theorems in different contexts that share the same principle. For example,
\cite{Zung_AA2018,ZungThien_Stochastic2017} treated the cases of Liouville torus actions and tensor fields, conformal tensor fields and differential operators, and \cite{JiangRatiuZung_Normal2024,Zung_Rational2025}
treated the cases of associated torus actions around singular points of arbitrary vector fields.

Among my contributions to mathematics, the toric conservation principle is probably the most important, because it is so natural, beautiful, and useful, and it contains not only mathematics but also philosophy. 

Take, for example, the classical Liouville--Mineur theorem on the existence of action-angle variables. Standard proofs of this theorem may be rather long, but with the toric conservation principle, it becomes almost trivial: Since the symplectic structure is preserved by the Hamiltonian vector field, it is also preserved by the Liouville torus action, hence the Liouville torus action is symplectic. But near a Liouville torus the symplectic form is exact (its cohomology class is trivial) because its restriction to the Liouville torus vanishes, the symplectic torus action is automatically a Hamiltonian torus action, and its corresponding momentum map gives us the action functions. A self-contained proof of the action-angle variables theorem (which also includes the proof of the toric conservation principle in this case), which is only a few pages long, can be found in my action-angle paper \cite{Zung_AA2018}. 

Thanks to the
toric conservation principle, we can generalize the existence of
action-angle variables from the classical Hamiltonian cases to a lot of other situations, including integrable systems on contact manifolds, on quasi-Poisson manifolds, on presymplectic manifolds, 
on Dirac manifolds, etc., thus recovering many previous results of other authors and obtaining some new results as well, see 
\cite{Zung_AA2018} and references therein. 
Alain Chenciner, who is famous for his work in celestial mechanics, 
told me that he was the referee of my paper \cite{Zung_AA2018}. 
He liked this paper so much that he even gave several conference talks about it. 

During the period 2017-2019 I visited Shanghai Jiao Tong University several times to work with my great friend Tudor Ratiu.
In particular, Tudor Ratiu, Kai Jiang and I developed further
the toric conservation principle and applied
it to many different problems of \emph{simultaneous normalization}
of dynamical systems together with their background geometric structures at singular points. 
The background structures here can be singular volume forms, singular symplectic or contact structures, etc. 
The main idea is that, according to the toric conservation principle, the associated torus action also preserves the background geometric structure, and we can linearize the associated torus action in such a way that
the background geometric structure will be also put in normal form. 

Our paper \cite{JiangRatiuZung_Normal2024} with Ratiu and Jiang is probably the first paper to treat \emph{simultaneous singular normal forms} in a systematic way, but it was rejected three times before finally being accepted in a journal. Despite negative opinions by some referees, I hope that many people will accept the toric conservation principle as something natural and important. 

\section{Generalizations of toric manifolds}

When all the singularities of a proper integrable Hamiltonian system with $n$ degrees of freedom
are nondegenerate and elliptic, then we have a Liouville $\mathbb{T}^n$-action near every singular level set, the level set space is a locally convex integral affine manifold with boundary and corners (the boundary and corners correspond to the elliptic singularities). The local-global convexity principle implies that
under some compactness or properness conditions an integral affine manifold with locally convex boundary and corners is globally convex, and via this principle one can obtain the global intrinsic convexity of the level set spaces of integrable Hamiltonian systems with elliptic singularities on compact manifolds, and also the \emph{Atiyah--Guillemin--Sternberg convexity theorem} for the convexity of momentum maps of 
Hamiltonian torus actions, the \emph{Kirwan convexity theorem} for  Hamiltonian actions of compact Lie groups, and its generalizations to the case of proper symplectic groupoids, see \cite{Zung_Proper2006} and references therein. 

The classification of integrable Hamiltonian systems with nondegenerate elliptic singularities  on compact symplectic manifolds of dimension $2n$ was done by Delzant \cite{Delzant_Convex1988} (modulo the global convexity result for the base space) who showed that, up to isomorphisms, there is a one-to-one correspondence between such systems and 
their \emph{moment polytopes} which serve as their level set spaces which are now also called \emph{Delzant polytopes}: a Delzant polytope
is a polytope such that each vertex looks like a standard corner in $\mathbb{R}^n$. In algebraic geometry, such special integrable systems appear as \emph{toric manifolds},
see, e.g., \cite{Audin_Torus2004}. They admit not only symplectic structures, but also compatible complex structures, turning them into Kähler manifolds together with a \emph{complex torus action} of $(\mathbb{C}^*)^n$ with exactly one open dense free orbit. 

I know of 5 types of generalizations of toric manifolds, and all of them can be constructed using integrable systems with particular classes of singularities:
\begin{enumerate}
\item \emph{Topological toric manifolds}.
\item \emph{Toric degenerations}, related to integrable systems with \emph{spherical singularities}.
\item \emph{Presymplectic toric manifolds} and their quotient spaces, which are \emph{toric orbifolds} or \emph{toric quasifolds}, also called \emph{noncommutative toric manifolds}.
\item Toric manifolds with some other background structure (instead of symplectic): contact, b-symplectic,  Poisson, etc. 
\item \emph{Almost-toric}, or \emph{toric-focus}, or 
\emph{semitoric} manifolds, related to focus-focus singularities.
\end{enumerate}

For toric manifolds there is a very important notion of \emph{fans}, which I could not really understand conceptually until the day a student of mine named Nguyen Van Minh and I studied nondegenerate integrable systems without any first integral, i.e. nondegenerate $\mathbb{R}^m$-actions on $m$-dimensional manifolds \cite{ZungMinh_nActions2014}. This special class of integrable systems is quite large; it contains all toric manifolds, but also 
all topological toric manifolds in the sense of 
Ishida--Fukukawa--Masuda \cite{IFM_TopologicalToric2013},
plus many other things. 

In particular, in \cite{ZungMinh_nActions2014} we recovered the notion of fans by dynamics instead of algebra, and this dynamical definition was much easier for me to fathom. Some Japanese mathematicians probably really liked \cite{ZungMinh_nActions2014}, because we got a prize from the Mathematical Society of Japan for this paper.
We invented the word \emph{elbolic} by combining the words elliptic and hyperbolic together, to denote a particular type of corank-2 nondegenerate singularities of integrable systems without first integrals, and systems with this type of singularities give rise to  topological toric manifolds. Another fun fact: topological toric manifolds also admit ``moment polytopes'', but sometimes they are fake, i.e. not equivalent to true polytopes. 

Another class of generalizations of toric manifolds appears in the form of \emph{integrable Hamiltonian systems with spherical singularities}; they are related to compact Lie groups and the 
so-called \emph{toric degenerations}.
The \emph{bending flows} 
of 3D polygons \cite{Bouloc_Bending2018}, the \emph{Gelfand--Cetlin system} on $u(n)^*$
\cite{BoulocMirandaZung_GelfandCetlin2018}, the geodesic flow on $S^n$ together with 
first integrals related to Vilenkin's \emph{polyspherical coordinates} \cite{Kerr_Spherical2021}, and \emph{compactified Ruijsenaars--Schneider systems} 
\cite{FeherDullin_Spherical2026} are some known examples of non-toric integrable systems with spherical singularities, whose singularities have been studied. All these systems share the following very remarkable properties:

\begin{itemize}
\item All their singular level sets are \emph{smooth isotropic or Lagrangian submanifolds} of the ambient symplectic manifolds.
\item Their level set spaces are \emph{convex polytopes}, which are different from Delzant polytopes:
there are vertices that do not look like standard corners in $\mathbb{R}^n$.
\item The singular level sets are \emph{spherical}: they are either spheres (of any dimension), or products of spheres, or can be constructed as quotients or crossed products of a chain of compact groups. 
\end{itemize}

Take the general Gelfand--Cetlin system on $u(n)^*$, whose singularities have been studied by D. Bouloc, E. Miranda and myself \cite{BoulocMirandaZung_GelfandCetlin2018} for example. We can describe geometrically every singular level of this system starting from the corresponding
Gelfand--Cetlin triangle of eigenvalues, but the exact description is quite involved.
One day, while on a visit to IBS in Pohang, invited by Yong-Geun Oh,
I wanted to achieve the final description of these singularities in the general case, because my colleagues and I had some idea on how to describe them but we could not yet arrive at a clear formulation. I then made the decision to go to sleep and to keep thinking about it during my sleep, and it worked! When I woke up, I just wrote down in our paper \cite{BoulocMirandaZung_GelfandCetlin2018} what I saw during my sleep, and so far no one complained about that ``sleepy'' description yet. It was a really memorable personal experience for me about ``sleep work''. 

A general theory of spherical singularities of integrable Hamiltonian systems is still lacking. Maybe somebody should work on it, because it may have very interesting connections to algebraic geometry and group theory, as well as to some physical problems. 

There is another type of generalizations of toric manifolds,
called \emph{presymplectic toric manifolds}, that T. Ratiu and I studied and classified in \cite{RatiuZung_Irrational2019}. This paper also contains a generalization of 
Atiyah--Guillemin--Sternberg convexity theorem to the presymplectic case. 
The classification of presymplectic toric manifolds involves \emph{momentum polytopes}, which can be irrational. When the momentum polytope is rational, the quotient of the toric presymplectic manifold by the isotropy foliation will be a \emph{symplectic toric orbifold}, but when the momentum polytope is irrational, this quotient will not be a manifold or an orbifold but rather a
\emph{quasifold} in the sense of 
Battaglia--Prato \cite{BattagliaPrato_Quasifolds2001}, or some authors would call them \emph{noncommutative toric manifolds}. 

I never studied toric manifolds with contact or generalized symplectic structures myself, so I will just cite here some articles that I found on the subject: Eugene Lerman \cite{Lerman_ContactToric2002} (contact toric manifolds), Guillemin--Miranda--Pires--Scott
\cite{GMPS_BSymplecticToric2015} (b-symplectic toric manifolds), Wei Hong \cite{Hong_PoissonToric2019} (toric Poisson manifolds). 

Finally, the last type of generalization of toric manifolds that I know concerns the integrable Hamiltonian systems that admit
not only elliptic singularities but also focus-focus singularities, but no hyperbolic singularities.
Such systems are called \emph{almost toric} or \emph{toric-focus} systems, and their geometry has been studied by many authors, 
in particular in relation with \emph{Calabi-Yau manifolds},
\emph{mirror symmetry}, and \emph{tropical geometry},
see, e.g., \cite{LeungSymington_AlmostToric2010, CastanoMatessi_Lagrangian2009, PRS_AlmostToric2015, VenugopalanWoodward_Tropical2026} and references therein. 
The geometry of semitoric systems, i.e. integrable Hamiltonian systems with 2 degrees of freedom admitting a global $\mathbb{T}^1$-action, has been extensively studied by 
many authors, see, e.g., \cite{AHP_Semitoric2025,
PelayoSan_Semitoric2009,San_Moment2007} and references therein.
In particular, a theory of momentum polytopes was developed for such systems by V\~u Ng\d{o}c in \cite{San_Moment2007}.
Local and global convexity properties of ``tropical'' integral affine structures arising from toric-focus systems were 
studied by T. Ratiu, Ch. Wacheux and myself in \cite{RWZ_ToricFocus2023}.

\section{KAM theory near singularities}

The \emph{Kolmogorov condition}
$$\det(\partial^2 H / \partial I_j\partial I_j) \neq 0$$
where $H$ is an integrable Hamiltonian function, and 
$\det(\partial^2 H / \partial I_j\partial I_j)$ is the determinant of the Hessian matrix of $H$ with respect to action variables $(I_1,\hdots,I_n)$, is a very important nondegeneracy condition
used in the proof of the KAM theorem \cite{Arnold_Stable1963,Kolmogorov_Stable1954,Moser_Stable1973}.
Though intuitively this condition is satisfied for most integrable Hamiltonian systems, verification for a given system is usually a very tedious computational work. For example, Horozov \cite{Horozov_Kolmogorov1990} made elaborate computations of Abelian integrals to show that the Kolmogorov condition is satisfied for the spherical pendulum.

For analytic integrable systems, if the Kolmogorov condition is satisfied somewhere, then it is satisfied almost everywhere due to the analyticity. Thus, to show that the Kolmogorov condition is satisfied almost everywhere, it is enough to verify it near something special, e.g. a nondegenerate singularity.  

In \cite{Knorrer_Kolmogorov1985} Knörrer proposed a method for checking the Kolmogorov condition near
hyperbolic singularities of corank 1 and corank 2, by looking at the singular asymptotic behavior of the action functions near these singularities. The idea of Knörrer can be extended to all kinds of other singularities (except the elliptic ones, where action functions have a regular behavior). 

Combining Knörrer's ideas with the topological decomposition theorem and the asymptotics of action functions near singularities (these asymptotics are symplectic invariants of the singularities), in \cite{Zung_Kolmogorov1996, BauZung_NearIntegrable1997, Zung_Kolmogorov2007} I showed the following result which makes the verification of the Kolmogorov condition easier in many cases: 

\emph{The Kolmogorov condition is automatically satisfied near nondegenerate focus-focus and hyperbolic singularities of rank 0}.

Once we know that the Kolmogorov condition for a given integrable Hamiltonian system is satisfied, then the KAM theorem says that, under a small perturbation, a majority (in measure) of Liouville tori of the system will survive, in the sense that they will be perturbed but will still remain tori on which the Hamiltonian flow is still quasi-periodic. Those surviving tori are called KAM tori. One may notice that these KAM tori fill most of the ambient symplectic manifold (the complement set is of small measure if the perturbation is small), and they form a torus fibration over a ``fat'' Cantor subset of the base space. From the point of view of \emph{persistent homology}, this fibration contains the same topological information as the regular fibration by Liouville tori. In particular, the KAM tori
also have non-trivial monodromy around focus-focus singularities, see, e.g., \cite{BCFT_KAM2007}. 

\section{Some other topics}

{\bf Reduced integrability}

When people talk about the integrability of a system, they often actually mean its \emph{reduced integrability}, i.e. the integrability of a \emph{reduced system} with respect to some symmetries or first integrals. A natural question arises: what is the relation between reduced integrability and original integrability? In \cite{Zung_Torus2006}, I showed the following result:

\emph{For proper Hamiltonian systems, reduced integrability is equivalent to integrability}.

The problem of \emph{reconstruction}, i.e. going from a reduced system to its original system in order to study the dynamics and integrability of the original systems, is an important problem studied by many authors, see Jovanović \cite{Jovanovic_Symmetries2008} and Fehér and Fairon \cite{FeherFairon_Integrable2026} for example.

In the non-Hamiltonian case, the reconstruction process may fail to produce quasi-periodicity from the quasi-periodicity of the reduced system, see Fass\`o--Garc\'ia-Naranjo--Giacobbe  \cite{FGG_QuasiPeriodicity2015}, and there are non-Hamiltonian systems which are not integrable but which become integrable after reduction \cite{FGG_QuasiPeriodicity2015, Zung_Torus2006}.

{\bf Integrability of foliations} 

\emph{Singular foliations}, in the sense of Stefan-Sussmann, may be viewed as a generalization of dynamical systems, where the time itself has several instead of just one dimension. Many notions can be extended naturally from dynamical systems to foliations, including first integrals, infinitesimal symmetries, integrability, etc. 

When some authors talk about singular foliations, they actually mean foliations arising from \emph{Lie algebroids} and \emph{Lie groupoids} (the orbits of a Lie algebroid form a foliation), and use the cohomological theory of Lie algebroids and Lie groupoids to study them. However, not all foliations arise from Lie algebroids (at least, not in a natural way), and a more general approach to study foliations is to use
\emph{Nambu structures} (a kind of leaf-wise volume form), see \cite{DufourZung_PoissonBook2005}. In particular, one can develop the theory of linearization, local normal forms, and \emph{deformation cohomology} of singular foliations by using Nambu structures  
\cite{DufourZung_PoissonBook2005, MonnierZung_Deformation2020,
Zung_Nambu2013}. 

Ghys, Langevin and Walczak in 1988 \cite{GLW_Entropy1988} generalized the notion of entropy of a dynamical system to the case of regular foliations, and studied the relationship of their entropy with the holonomy pseudogroups and the dynamical complexity of the leaves. In \cite{Zung_Entropy2011} I gave a more general definition of \emph{entropy of geometric structures}, which works for singular foliations and for other geometric structures as well. 
Of course, we expect \emph{integrable 
singular foliations} to have zero entropy. 

The generalization of the notion of integrability to singular foliations involves the 
notion of \emph{commuting foliations} (in lieu of commuting vector fields) studied in \cite{ZungMinh_Foliations2013} by T.H. Minh and myself. Using this idea of commuting foliations or Nambu structures, a series of \emph{integrable plane robots} (or more generally, integrable systems on linkage spaces) with nondegenerate singularities was constructed in
a paper by T. Ratiu and myself \cite{RatiuZung_PlaneRobots2020}. Philosophically, robots should be integrable, and many of their possible movements should
commute with each other to avoid chaos?!

{\bf Smooth and symplectic classification of singular level sets}

Bolsinov and Izosimov \cite{BolsinovIzosimov_Focus2019}
studied \emph{smooth invariants} of focus-focus singularities, and
showed that the topological decomposition of nondegenerate singularities of integrable Hamiltonian systems cannot be made smooth in general when there are focus-focus components.

The classification of singularities up to symplectomorphisms  
will involve formal Taylor series which appear as cohomology classes in the hyperbolic and focus-focus cases, see, e.g.,  
Dufour--Molino--Toulet
\cite{DMT_Invariants1994} and V\~u Ng\d{o}c \cite{San_InvariantsFocus2003}. A general idea is that most, if not all, symplectic invariants of singular level sets of integrable Hamiltonian systems are encoded in the singular asymptotic behavior of the action functions (i.e. the integral affine structure) near the corresponding singular point on the level set space, see, e.g., the papers by Bolsinov, Guglielmi, Kudryavtseva, Oshemkov and Martynchuk \cite{BGK_Cusp2018,KudryavtsevaMartynchuk_Parabolic2021,KudryavtsevaOshemkov_Symplectic2021,Kudryavtseva_An2025}.

{\bf Infinite-dimensional systems}

There are many evolutionary equations or PDEs, such as the Korteweg--de Vries (KdV) equation, that may be viewed as integrable dynamical systems living in some infinite dimensional functional spaces. They will usually contain finite-dimensional integrable sub-systems. 

A qualitative study of integrable infinite-dimensional systems is not easy because one needs to do a lot of functional analysis using all kinds of different norms. Nevertheless, once a convenient functional analysis setting is found, one can apply the infinite-dimensional version of the Poincaré--Birkhoff normalization, action-angle coordinates, as well as KAM theory, to these infinite-dimensional systems, see, e.g., the book by Kappeler and Pöschel \cite{KappelerPoschel_KdVKAM2003} and the article by Kuksin and Perelman \cite{KuPe_Vey2010}. 

Thomas Kappeler and other mathematicians have written hundreds of papers on normal forms and perturbations of infinite-dimensional integrable systems, and he also invited me to collaborate with him, together with P. Topalov and P. Lohrmann, on the focusing nonlinear Schrödinger equation \cite{KLTZ_NLS2009}.

Though maybe it is not yet written anywhere,
near singular points of analytic infinite-dimensional integrable systems there must also exist intrinsic associated analytic \emph{infinite-dimensional torus actions}. An infinite-dimensional torus is also a compact Abelian group, and its action on a Hilbert space can be linearized by the same averaging formula as in the finite-dimensional case, giving rise to the Poincaré--Birkhoff normalization of the system. General solutions of proper integrable infinite-dimensional systems like KdV will lie on \emph{infinite-dimensional Liouville tori}. The topology on each such torus induced from the ambient Hilbert space is the product topology of an infinite product of circles, and hence these Liouville tori are compact even though they are infinite-dimensional.

\section*{Acknowledgements}

I would like to thank my friend and colleague Pierre Gillibert, who helped me with Claude 
(the AI) in the preparation of this paper. In particular, Claude searched for relevant references, proofread the first draft, pointed out a lot of typos and small errors, and gave many suggestions for the improvement of the paper.

This paper is submitted to a special issue of Acta Math. Vietnam. I would like to thank the editors for their invitation to submit this paper.

Many thanks in advance to the referees and other people who read the first version of this paper for their feedback. 

\bibliographystyle{amsplain}

\end{document}